\documentclass[10pt,twoside]{article}

\usepackage[T1]{fontenc}
\usepackage[utf8]{inputenc}
\usepackage{lmodern}
\usepackage[a4paper,left=1.17in,right=1.17in,top=0.82in,bottom=1.02in,headheight=12pt,headsep=24pt]{geometry}
\usepackage{amsmath,amssymb,amsthm}
\usepackage{array}
\usepackage{booktabs}
\usepackage{fancyhdr}
\usepackage{microtype}
\usepackage[hypertexnames=false,hidelinks]{hyperref}

\fancypagestyle{plain}{%
  \fancyhf{}%
  \fancyfoot[C]{\thepage}%
}

\usepackage{titlesec}
\titleformat{\section}[block]
  {\normalfont\scshape\centering}
  {\thesection.}{0.5em}{}
\titlespacing*{\section}{0pt}{1.0\baselineskip}{0.7\baselineskip}

\theoremstyle{plain}
\newtheorem{theorem}{Theorem}
\newtheorem{corollary}{Corollary}
\newtheorem{lemma}{Lemma}
\newtheorem{proposition}{Proposition}

\newcommand{\Cl}{\operatorname{Cl}}
\newcommand{\Irr}{\operatorname{Irr}}

\newcommand{\Z}{\operatorname{Z}}

\begin{document}

\begin{titlepage}
\thispagestyle{plain}
\begin{center}
  \vspace*{0.22in}
  {\large\scshape A Sharp Lower Bound for Harada Numbers\\[2pt]
  of Groups of Order 512\par}
  \vspace{0.45in}
  {\scshape Louai Harouni\par}
\end{center}
\vspace{0.34in}
\begin{abstract}
For a finite group $G$, its Harada number is the product of its conjugacy
class sizes divided by the product of its irreducible complex character degrees.
We prove that every nonabelian group of order $512$ has Harada number at least
$2^{14}$, and that this bound is attained by the dihedral group of order $512$.
In particular, Harada's conjecture II holds for every group of this order.
The proof combines the class equation and the character degree-sum formula with
column orthogonality. These yield two possible numerical distributions for a
counterexample, both of which are excluded by a fixed-point argument on an
abelian normal subgroup.
\end{abstract}
\vspace{0.15in}

\section{Introduction}
Let $\Cl(G)$ and $\Irr(G)$ denote the conjugacy classes and the irreducible
complex characters of a finite group $G$, respectively. Set
\begin{equation}\tag{1}
 h(G)=\frac{\displaystyle\prod_{K\in\Cl(G)}|K|}
 {\displaystyle\prod_{\chi\in\Irr(G)}\chi(1)}.
\end{equation}

Harada's conjecture II asserts that $h(G)$ is an integer for every finite
group $G$. Abe \cite{Abe} studies this ratio using Gramian determinants and
obtains criteria for its integrality, together with explicit calculations for
several families.

Sugimoto \cite{Sugimoto} reports that, using GAP, the conjecture was verified
for all finite groups of order less than $1000$, with the exception of groups
of order $512$. The result below provides a theoretical proof for this
remaining order and establishes a sharp lower bound in the nonabelian case.

\begin{theorem}
If $G$ is a nonabelian group of order $512$, then
\[
 h(G)\geq 2^{14}.
\]
The bound is attained by the dihedral group of order $512$.
\end{theorem}

\begin{corollary}
Harada's conjecture II holds for every group of order $512$.
\end{corollary}

The proof uses elementary inequalities for conjugacy class sizes and character
degrees to reduce a hypothetical counterexample to two numerical
distributions. Column orthogonality then supplies a quotient of order $16$,
and a conjugation action on an abelian normal subgroup excludes both
distributions. The case $|G:G'|=4$ uses the classical classification of finite
$2$-groups with Klein four abelianization. No enumeration of groups of order
$512$ is used.

\vfill
\noindent\textit{2020 Mathematics Subject Classification.} Primary 20C15; Secondary 20D15.\\
\noindent\textit{Key words and phrases.} Harada's conjecture II, Harada number, finite
$2$-group, conjugacy class size, irreducible character degree.
\end{titlepage}

\section{Notation and numerical bounds}
Throughout the proof, $G$ is nonabelian of order $512=2^9$. For $i,j\geq0$,
put
\[
 a_i=\#\{K\in\Cl(G): |K|=2^i\},\qquad
 b_j=\#\{\chi\in\Irr(G):\chi(1)=2^j\},
\]
and write
\[
 z=a_0=|\Z(G)|,\qquad q=b_0=|G:G'|,\qquad
 k=|\Cl(G)|=|\Irr(G)|.
\]
Conjugacy class sizes and irreducible character degrees of a $2$-group are
powers of $2$. Hence
\begin{equation}\tag{2}
 h(G)=2^e,\qquad e=\sum_{i\geq1}ia_i-\sum_{j\geq1}jb_j\in\mathbb Z.
\end{equation}
The class equation, the character degree-sum formula, and equality of the
numbers of classes and irreducible characters give
\begin{equation}\tag{3}
 \sum_{i\geq0}2^ia_i=512,\qquad
 \sum_{j\geq0}4^jb_j=512,\qquad
 \sum_{i\geq0}a_i=\sum_{j\geq0}b_j=k.
\end{equation}

The quotient $G/G'$ is noncyclic: otherwise $G/\Phi(G)$ would be cyclic, and
the Burnside basis theorem would imply that $G$ is cyclic. Also, $G/\Z(G)$
is noncyclic. Consequently,
\begin{equation}\tag{4}
 q\geq4,\qquad z\in\{2,4,8,16,32,64,128\}.
\end{equation}

\noindent\textbf{The case $q=4$.}
Here $G/G'\cong C_2\times C_2$. By \cite[Chapter 5, Theorem 4.5]{Gorenstein},
$G$ is dihedral, semidihedral, or generalized quaternion. In each case it
has a cyclic subgroup $A=\langle a\rangle$ of order $256$ and an element
$b\notin A$ with
\[
 b^{-1}ab=a^r,\qquad r=-1\text{ or }127\pmod{256}.
\]
Since $\gcd(r-1,256)=2$, precisely two elements of $A$ are fixed by
conjugation by $b$. The other elements of $A$ form $127$ classes of size $2$.
If $x\notin A$, then $C_A(x)$ has order $2$ and
$|C_G(x):C_A(x)|=2$, so $|C_G(x)|=4$. Thus the elements outside $A$ form two
classes of size $128$, and
\begin{equation}\tag{5}
 a_0=2,\qquad a_1=127,\qquad a_7=2.
\end{equation}
Every $\chi\in\Irr(G)$ has degree at most $2$. Indeed, if
$\lambda\in\Irr(A)$ is a constituent of $\chi|_A$, Frobenius reciprocity
makes $\chi$ a constituent of $\lambda^G$, whose degree is $2$. There are
four linear characters, so $4+4b_1=512$ gives $b_1=127$. Therefore
\[
 e=127+2\cdot7-127=14.
\]
This proves Theorem 1 when $q=4$. In the subsequent reductions we assume
$q\geq8$.

\begin{lemma}
For $x\in G\setminus\Z(G)$ and $\chi\in\Irr(G)$,
\begin{equation}\tag{6}
 |x^G|\leq\min\left\{\frac{512}{q},\frac{256}{z}\right\},
 \qquad \chi(1)^2\leq\frac{512}{z}.
\end{equation}
\end{lemma}
\begin{proof}
Every conjugate of $x$ lies in $xG'$, so $|x^G|\leq|G'|=512/q$. Also,
$\langle x,\Z(G)\rangle\leq C_G(x)$ and
$|\langle x,\Z(G)\rangle|\geq2z$, giving the other class-size bound.
For $c\in\Z(G)$, Schur's lemma gives $|\chi(c)|=\chi(1)$. The character
norm identity therefore implies
\[
 z\chi(1)^2\leq\sum_{g\in G}|\chi(g)|^2=512.
\]
\end{proof}

\begin{lemma}
Suppose that real numbers $\alpha,\beta,\gamma$ satisfy
\begin{equation}\tag{7}
 i\geq\alpha 2^i+\beta\quad(a_i\neq0,\ i\geq1),\qquad
 j\leq\gamma4^j+\beta\quad(b_j\neq0,\ j\geq1).
\end{equation}
Then
\begin{equation}\tag{8}
 e\geq512(\alpha-\gamma)+(\gamma+\beta)q-(\alpha+\beta)z.
\end{equation}
\end{lemma}
\begin{proof}
By (3),
\[
 \sum_{i\geq1}ia_i\geq\alpha(512-z)+\beta(k-z),\qquad
 \sum_{j\geq1}jb_j\leq\gamma(512-q)+\beta(k-q).
\]
Subtracting cancels the terms involving $k$ and proves the result.
\end{proof}

\begin{proposition}
If $q\geq8$ and $e<14$, then $q=8$ and $z\in\{2,4\}$.
\end{proposition}
\begin{proof}
For $z\geq8$, Lemma 1 gives the ranges in the following table. Direct
substitution verifies (7) for each row. The last column is the lower bound
in (8), using the weaker inequality $q\geq4$.

\begin{center}
\small
\renewcommand{\arraystretch}{1.2}
\begin{tabular}{c c c c c}
\toprule
$z$ & $(\alpha,\beta,\gamma)$ & Range of $i$ & Range of $j$ & Bound for $e$\\
\midrule
$8$   & $\left(\frac{2}{15},\frac{11}{15},\frac{19}{240}\right)$ & $1\leq i\leq5$ & $1\leq j\leq3$ & $\frac{481}{20}$\\
$16$  & $\left(\frac{3}{14},\frac47,\frac{3}{28}\right)$ & $1\leq i\leq4$ & $1\leq j\leq2$ & $45$\\
$32$  & $\left(\frac13,\frac13,\frac16\right)$ & $1\leq i\leq3$ & $1\leq j\leq2$ & $66$\\
$64$  & $\left(\frac12,0,\frac14\right)$ & $1\leq i\leq2$ & $j=1$ & $97$\\
$128$ & $\left(\frac12,0,\frac14\right)$ & $i=1$ & $j=1$ & $65$\\
\bottomrule
\end{tabular}
\end{center}

All these bounds exceed $14$, so $z\leq4$. If $q\geq16$, then every
noncentral class has size at most $32$. The first-row coefficients apply:
$z\geq2$ bounds character degrees by $16$, and the degree inequality also
holds for $j=4$. They give
\[
 e\geq\frac{416}{15}+\frac{13q}{16}-\frac{13z}{15}
 \geq\frac{559}{15}>14.
\]
Since $q$ is a power of $2$, the only remaining value is $q=8$.
\end{proof}

\section{The possible class and character distributions}
\begin{lemma}
Suppose $q\geq8$ and $e<14$. Then $a_6=6$, and every nonlinear
irreducible character vanishes on every class of size $64$.
\end{lemma}
\begin{proof}
Proposition 1 gives $q=8$, $z\in\{2,4\}$, and $|G'|=64$. Put $m=a_6$.
The first-row class inequality in the table holds for $1\leq i\leq5$,
whereas
\[
 6-\left(\frac{2}{15}\,64+\frac{11}{15}\right)=-\frac{49}{15}.
\]
Retaining this correction in the proof of Lemma 2 gives
\begin{equation}\tag{9}
 e\geq\frac{416}{15}+\frac{13q}{16}-\frac{13z}{15}-\frac{49m}{15}.
\end{equation}
If $m\leq5$, then $z\leq4$ yields $e\geq433/30>14$. Thus $m\geq6$.
A class of size $64$ is an entire coset of $G'$, and it cannot be the
identity coset, since it does not contain $1$. There are seven nonidentity
cosets, so $m\leq7$.

The character degree-sum formula is
\begin{equation}\tag{10}
 b_1+4b_2+16b_3+64b_4=126.
\end{equation}
In particular, $b_1\equiv2\pmod4$, so a degree-$2$ irreducible character
exists. If $|x^G|=64$, column orthogonality gives
\[
 \sum_{\chi\in\Irr(G)}|\chi(x)|^2=|C_G(x)|=8.
\]
The eight linear characters already contribute $8$, so every nonlinear
character vanishes at $x$.

If $m=7$, every nonlinear character vanishes outside $G'$. A character
$\chi$ of degree $2$ would then satisfy
\[
 512=\sum_{g\in G'}|\chi(g)|^2\leq|G'|\chi(1)^2=256,
\]
a contradiction. Therefore $m=6$.
\end{proof}

\begin{lemma}
Under the hypotheses of Lemma 3, $b_1=2$.
\end{lemma}
\begin{proof}
Let $H$ be the complement of the six classes of size $64$. Then $|H|=128$,
and every nonlinear character vanishes outside $H$. For a degree-$2$
irreducible character $\chi$, the norm identity gives
\[
 512=\sum_{h\in H}|\chi(h)|^2\leq128\cdot4=512.
\]
Hence $|\chi(h)|=2$ for every $h\in H$. Choose a unitary representation
$\rho$ affording $\chi$. A unitary $2\times2$ matrix has trace of absolute
value $2$ exactly when it is scalar. Since $\chi$ is zero outside $H$, it
follows that
\[
 H=\{g\in G:\rho(g)\text{ is scalar}\}.
\]
Thus $H$ is a normal subgroup. The same norm argument applies to every
degree-$2$ irreducible representation, so all of them are scalar on $H$.

Put $K=[H,G]$, $P=G/K$, and $B=H/K$. Then $K\leq G'\cap H$,
$B\leq\Z(P)$, and $|P:B|=4$. Also, $K$ lies in the kernel of every
degree-$2$ irreducible representation of $G$. Therefore $P$ has a degree-$2$
irreducible representation and is nonabelian. Since a group with cyclic
quotient by a central subgroup is abelian, $P/B\cong C_2\times C_2$.

Choose $x,y\in P$ with $P=\langle x,y,B\rangle$. Then $x^2,y^2\in B\leq\Z(P)$
and $[x,y]\in B$. Thus $[x,y]^2=[x^2,y]=1$. Nonabelianness now gives
$P'=\langle[x,y]\rangle\cong C_2$. As $P'=G'/K$, we obtain
\[
 |P|=|G:G'|\,|G':K|=8\cdot2=16.
\]
The group $P$ has eight linear characters. Its remaining character degrees
have squares summing to $16-8=8$, so it has precisely two irreducible
characters of degree $2$. All degree-$2$ characters of $G$ factor through
$P$, and inflation gives the converse. Hence $b_1=2$.
\end{proof}

\begin{proposition}
If $q\geq8$ and $e<14$, precisely one of the following numerical
distributions must hold. Unlisted entries are zero.
\end{proposition}
\begin{center}
\small
\renewcommand{\arraystretch}{1.25}
\begin{tabular}{c p{0.39\linewidth} p{0.31\linewidth}}
\toprule
$z$ & Nonzero class counts & Nonzero character counts\\
\midrule
$2$ & $a_0=2,\ a_1=31,\ a_5=2,\ a_6=6$ & $b_0=8,\ b_1=2,\ b_2=31$\\
$4$ & $a_0=4,\ a_1=28,\ a_2=1,\ a_5=2,\ a_6=6$ & $b_0=8,\ b_1=2,\ b_2=31$\\
\bottomrule
\end{tabular}
\end{center}
\begin{proof}
For $1\leq i\leq6$ and $1\leq j\leq4$, define
\[
 \delta_i=i-\frac{2}{15}2^i-\frac{11}{15},\qquad
 \eta_j=\frac{19}{240}4^j+\frac{11}{15}-j.
\]
Their values are
\[
 (\delta_1,\ldots,\delta_6)
 =\left(0,\frac{11}{15},\frac{18}{15},\frac{17}{15},0,-\frac{49}{15}\right),
\]
\[
 (\eta_1,\ldots,\eta_4)
 =\left(\frac1{20},0,\frac{14}{5},17\right).
\]
Using (3), the exact form of the coefficient calculation is
\[
 e=\frac{416}{15}+\frac{13q}{16}-\frac{13z}{15}
   +\sum_{i=1}^6\delta_i a_i+\sum_{j=1}^4\eta_j b_j.
\]
Substituting $q=8$, $a_6=6$, and $b_1=2$ gives
\begin{equation}\tag{11}
 15e=221-13z+11a_2+18a_3+17a_4+42b_3+255b_4.
\end{equation}

If $z=2$, the constant term is $195$. Since $e\in\mathbb Z$ and $e<14$,
all remaining terms must vanish. Thus $e=13$ and
$a_2=a_3=a_4=b_3=b_4=0$.

If $z=4$, put $W=11a_2+18a_3+17a_4$. Equation (11) and $15e\leq195$
give $b_3=b_4=0$ and $0\leq W\leq26$. Reduction modulo $15$ gives
$W\equiv11\pmod{15}$, so $W=11$ or $26$. The value $26$ is not a
nonnegative integer combination of $11$, $18$, and $17$. Hence $W=11$,
which forces $a_2=1$, $a_3=a_4=0$, and $e=12$.

In either case, equation (10) gives $b_2=31$, and therefore
$k=8+2+31=41$. For $z=2$, the remaining equations are
\[
 a_1+a_5=33,\qquad a_1+16a_5=63,
\]
giving $a_5=2$ and $a_1=31$. For $z=4$, they are
\[
 a_1+a_5=30,\qquad a_1+16a_5=60,
\]
giving $a_5=2$ and $a_1=28$.
\end{proof}

\section{The conjugation action and the proof of the theorem}
\begin{lemma}
A group of order $8$ cannot act faithfully by automorphisms on an abelian
group of order $64$ with exactly $33$ orbits.
\end{lemma}
\begin{proof}
Suppose that a group $Q$ of order $8$ acts faithfully by automorphisms on an
abelian group $S$ of order $64$ with $33$ orbits. Burnside's orbit-counting
lemma gives
\begin{equation}\tag{12}
 \sum_{1\neq u\in Q}|C_S(u)|=8\cdot33-64=200,
\end{equation}
where $C_S(u)$ denotes the fixed-point subgroup of $u$. Faithfulness makes
each of these seven fixed-point subgroups proper, so its order is a power of
$2$ at most $32$. If at most five terms in (12) were $32$, their sum would be
at most $5\cdot32+2\cdot16=192$. All seven terms cannot be $32$, since their
sum would be $224$. Thus exactly six terms are $32$ and the remaining term
is $8$.

Let $\gamma\in Q$ be the unique nonidentity element with
$|C_S(\gamma)|=8$. Choose $u\in Q\setminus\{1,\gamma\}$ and put
$v=u^{-1}\gamma$. Then $u,v\notin\{1,\gamma\}$, so
$|C_S(u)|=|C_S(v)|=32$. Write $S$ additively. For $w\in Q$, the endomorphism
$w-1$ has kernel $C_S(w)$, and hence
\[
 |(u-1)S|=|(v-1)S|=2,\qquad |(\gamma-1)S|=8.
\]
On the other hand, $\gamma=uv$ implies
\[
 (\gamma-1)S\subseteq u(v-1)S+(u-1)S.
\]
The subgroups on the right each have order $2$, so their sum has at most
$4$ elements. This contradicts $|(\gamma-1)S|=8$.
\end{proof}

\noindent\textbf{Proof of Theorem 1.}
The case $q=4$ was proved in Section 2. Suppose that $q\geq8$ and $e<14$.
Proposition 2 gives the two possible distributions. Set
\[
 S=\{x\in G:|x^G|\leq4\}.
\]
In either distribution, $|S|=64$ and $S$ is a union of exactly $33$
conjugacy classes. We first show that $S$ is a normal subgroup. For $x,y\in G$,
\begin{equation}\tag{13}
 |(xy)^G|\leq|G:C_G(x)\cap C_G(y)|\leq|x^G|\,|y^G|.
\end{equation}
If $x,y\in S$, this bounds $|(xy)^G|$ by $16$. Neither distribution
contains a class of size $8$ or $16$, so $xy\in S$. The set $S$ contains $1$,
is closed under inverses, and is invariant under conjugation. It is therefore
a normal subgroup.

Conjugation on a class of size at most $2$ has abelian image, so $G'$ fixes
every element of every such class. These classes contain at least $60$ elements
of $S$. Thus, for each $g\in G'$, the subgroup $C_S(g)$ has at least $60$
elements. A proper subgroup of $S$ has at most $32$ elements, so
$C_S(g)=S$. Consequently $G'\leq C_G(S)$.

If $x\in C_G(S)$, then $S\leq C_G(x)$ and $|x^G|\leq512/64=8$.
Since there is no class of size $8$, we have $x\in S$. Therefore
\[
 G'\leq C_G(S)\leq S.
\]
Both $G'$ and $S$ have order $64$, so
\[
 G'=C_G(S)=S.
\]
In particular, $S$ is abelian. Conjugation induces a faithful action of
$Q=G/S$, a group of order $8$, on $S$, since its kernel is
$C_G(S)/S=1$. Its orbits are exactly the $33$ conjugacy classes contained
in $S$, contradicting Lemma 5.

Hence $e\geq14$, and (2) gives $h(G)\geq2^{14}$. The calculation in the
case $q=4$ shows that equality is attained by the dihedral group of order
$512$.\hfill$\square$

\noindent\textbf{Proof of Corollary 1.}
If $G$ is abelian, then $h(G)=1$. Otherwise, equation (2) and Theorem 1 give
$h(G)=2^e$ for an integer $e\geq14$. Thus $h(G)$ is an integer in either case.
\hfill$\square$

\vspace{0.6\baselineskip}
\noindent\textbf{AI Use Declaration.}
OpenAI's ChatGPT was used for language editing, \LaTeX{} preparation, and
preliminary checks of exposition and calculations. The author has reviewed
the manuscript and takes full responsibility for the mathematical content,
arguments, and conclusions.

\noindent\textbf{Data Availability.} No datasets were generated or analysed during the current study.

\begin{center}
United Arab Emirates University, Al Ain, United Arab Emirates\\[3pt]
\texttt{Email: louaiharouni@gmail.com}
\end{center}

\end{document}